\documentclass[12pt]{amsart}
\IfFileExists{lmodern.sty}{%
  \usepackage[T1]{fontenc}
  \usepackage{lmodern}
  \usepackage{microtype}
}{%
  \usepackage[expansion=false]{microtype}
}
\usepackage{amsmath,amssymb,mathtools}
\usepackage[margin=1in]{geometry}
\usepackage[colorlinks=true,linkcolor=blue,citecolor=blue,urlcolor=blue]{hyperref}
\numberwithin{equation}{section}
\newtheorem{mainthm}{Theorem}

\newtheorem{theorem}{Theorem}[section]
\newtheorem{proposition}[theorem]{Proposition}
\newtheorem{lemma}[theorem]{Lemma}

\theoremstyle{remark}
\newtheorem{remark}[theorem]{Remark}

\newcommand{\Z}{\mathbb Z_2}
\newcommand{\RP}{\mathbb{RP}}
\newcommand{\cZ}{\mathcal Z}
\newcommand{\cF}{\mathcal F}
\newcommand{\mass}{\mathbf M}
\newcommand{\vol}{\operatorname{Vol}}
\newcommand{\area}{\operatorname{Area}}
\newcommand{\per}{\operatorname{Per}}

\newcommand{\cur}[1]{\mathopen{[\![}#1\mathclose{]\!]}}
\newcommand{\doi}[1]{\href{https://doi.org/#1}{doi:\,#1}}
\title[Widths of a sphere times a circle]{Min--max widths of the product\\ of a round two-sphere and a circle}

\author{M\'arcio Batista}
\author{Anderson Lima}
\address{CPMAT -- Instituto de Matem\'atica, Universidade Federal de Alagoas, Macei\'o, AL, 57072-970, Brazil}
\email{mhbs@mat.ufal.br}
\email{jose.lima@im.ufal.br}

\date{\today}

\begin{document}
\begin{abstract}
We compute the first two Almgren--Pitts widths of \(S^2(r)\times S^1(s)\) for all \(r,\,s>0\) and the third width when \(s/r\le 3/\pi\). For each fixed \(p\), the \(p\)-width equals \(8\pi r^2\lceil p/2\rceil\) for sufficiently large \(s/r\), with explicit sufficient bounds that depend on the parity of \(p\). The lower bound for even widths comes from simultaneous volume bisection in disjoint product regions and reflection across their boundaries. For odd widths, a lower area bound for minimal components that project onto the circle combines with the parity of multiplicities in an Allen--Cahn limit. Equatorial tori and unions of totally geodesic spheres occur as critical limits of explicit optimal sweepouts.
\end{abstract}
\maketitle

\section{Introduction}

The volume spectrum assigns a sequence of min--max values to the area functional on a space of cycles. Each value is obtained by minimizing the maximal area among families of cycles satisfying a prescribed topological condition. The parameter \(p\) measures the cup power of a degree-one cohomology class detected by a sweepout. Gromov and Guth established the order of growth of the widths, as discussed in \cite[Theorem 2.1, p.~323]{MNsurvey}. Liokumovich, Marques and Neves proved the Weyl law \cite[Theorem 1.1, p.~934]{LMN}. That law describes the asymptotic growth of the widths for a fixed metric. For a fixed \(p\), exact values depend on the geometry of the metric and on the topology of the sweepout.

Explicit calculations illustrate how the geometry enters. Batista and Lima constructed sharp sweepouts for the first three widths of round \(\RP^3\) and obtained further information about the fifth and ninth widths \cite[p.~5239]{BL}. Chodosh and Mantoulidis computed all widths of the round two-sphere \cite[Theorem 1.4, p.~247]{CM}. For products of round spheres, the work of Batista and Martins relates low widths to the characterization of low-index minimal hypersurfaces \cite[Theorem C]{BM}, as discussed in \cite[Sect.~6.2, p.~21]{CG}. Chen and Gaspar derive upper bounds for the volume spectrum of Riemannian submersions \cite[Theorem A, p.~2]{CG} and compute low widths in products of spheres and in Berger spheres \cite[Corollaries D and E, pp.~3--4]{CG}.

The circle factor gives the product \(M_{r,s}=S^2(r)\times S^1(s)\) a family of stable, totally geodesic spherical slices. A single slice represents a nonzero class in \(H_2(M_{r,s};\Z)\). A pair of slices bounds a product region, and the equatorial torus also bounds a region. The half-volume isoperimetric theorem identifies the smaller of their areas as the least perimeter at half volume 
\cite[Theorem 3.8(c), p.~204]{Ros}.
The isoperimetric problem for products of a circle and a space form was studied by Pedrosa and Ritor\'e \cite[Theorem 4.3 and the analysis on pp.~1386--1388]{PR}. Chen and Gaspar explicitly compute the first three widths of \(S^2(r)\times S^1(s)\) for \(s/r\le1/\pi\) in \cite[Remark 3, p.~23]{CG}. The first-width calculation in their proof of Corollary D \cite[p.~21]{CG}, together with their Theorem A, already gives the three equalities for \(s/r<2/\pi\). The endpoint follows directly from the half-volume comparison used below.

Put
\[
a=\frac{s}{r},\qquad A=4\pi r^2,\qquad T=4\pi^2rs=\pi aA.
\]
Here \(A\) is the area of one spherical slice and \(T\) is the area of the product of an equator with the circle. Throughout the paper, \(\omega_p\) denotes the Almgren--Pitts \(p\)-width in the component of zero of the space of flat cycles with coefficients in \(\Z\).

\begin{mainthm}\label{thm:low}
For every \(r,s>0\),
\[
\omega_1(M_{r,s})=\omega_2(M_{r,s})=\min\{T,2A\}.
\]
If \(a\le3/\pi\), then \(\omega_3(M_{r,s})=T\). In particular, if
\(2/\pi<a\le3/\pi\), then
\[
\omega_1(M_{r,s})=\omega_2(M_{r,s})=2A<\omega_3(M_{r,s})=T.
\]
\end{mainthm}

\begin{mainthm}\label{thm:long}
Let \(k\ge1\) be an integer. If \(a\ge2k/\pi\), then
\[
\omega_{2k}(M_{r,s})=2kA.
\]
If \(a\ge2k\), then
\[
\omega_{2k-1}(M_{r,s})=\omega_{2k}(M_{r,s})=2kA.
\]
In particular, for each fixed \(p\ge1\) and sufficiently large \(s/r\),
\[
\omega_p(M_{r,s})=8\pi r^2\left\lceil\frac p2\right\rceil .
\]
\end{mainthm}

We say that a stationary integral varifold \(V\) with smooth embedded minimal support is a regular realization of \(\omega_p\) if it belongs to the critical set of a minimizing sequence of \(p\)-sweepouts. In particular, \(\|V\|(M)=\omega_p\). We do not require that \(V\) be almost minimizing in annuli.

\begin{mainthm}\label{thm:realize}
For \(p=1,2\) and \(a\le2/\pi\), and for \(p=3\) and \(a\le3/\pi\), every equatorial torus realizes \(\omega_p(M_{r,s})\) with multiplicity one.

For \(k\ge1\), whenever \(p\in\{2k-1,2k\}\) and \(\omega_p(M_{r,s})=2kA\), any union of \(2k\) distinct spherical slices realizes \(\omega_p(M_{r,s})\) with multiplicity one on each slice. In particular, both types occur for \(p=1,2\) at \(a=2/\pi\).

If \(p\in\{2k-1,2k\}\) and \(a\ge2k\), every regular realization is a sum of spherical slices with total multiplicity \(2k\).
\end{mainthm}

The lower bound that controls the additional interval for \(\omega_3\) and the even widths is \(\omega_p\ge\min\{T,pA\}\). The simultaneous bisection property is classical \cite[p.~323]{MNsurvey}. The choice of \(p\) equal arcs allows one to evaluate the resulting perimeter lower bounds by reflection. For odd widths, this argument leaves one possible value below the target mass if the realization consists entirely of spherical slices. A geometric area estimate reduces to that setting for large \(a\), and the Allen--Cahn parity theorem excludes the intervening odd multiple of \(A\). The values in Theorem~\ref{thm:long} concern fixed \(p\) with \(a\) increasing. For fixed \(r,s\), \cite[Theorem 1.1, p.~934]{LMN} instead gives
\[
\lim_{p\to\infty}p^{-1/3}\omega_p(M_{r,s})
=a(2)(8\pi^2r^2s)^{2/3},
\]
where \(a(2)>0\) is the universal constant in the Weyl law.

The organization of the paper is the following. Section~\ref{sec:prelim} records the cycle-space, isoperimetric, and phase-transition results used in the proofs. Section~\ref{sec:bounds} establishes the bounds from the two factors and from reflection. Section~\ref{sec:long} proves the odd-width formula. Section~\ref{sec:realizations} identifies the critical realizations.

\section{Preliminaries}\label{sec:prelim}

\subsection{Cycles, sweepouts, and discretization}

Let \(M\) be a closed connected Riemannian manifold of dimension \(n+1\). Write \(\mathcal C(M)\) for the space of sets of finite perimeter, identified modulo null sets and equipped with the distance \(\vol(\Omega\triangle\Omega')\). 
We equip the component of zero \(\mathcal Z_n^0(M;\mathbb Z_2)\) with the topology induced by the intrinsic flat norm. The boundary map
\[
\partial:\mathcal C(M)\longrightarrow
\mathcal Z_n^0(M;\mathbb Z_2),
\qquad
\Omega\longmapsto\partial[[\Omega]],
\]
is a two-sheeted covering, whose deck transformation is given by complementation (see [6, Sect. 2.2, p. 986]). The class \(\bar\lambda\) associated with this covering generates
\[
H^1(\mathcal Z_n^0(M;\mathbb Z_2);\mathbb Z_2)
\cong\mathbb Z_2.
\]
For a finite cubical complex \(X\), a flat-continuous map \(\Phi:X\to\cZ_n^0(M;\Z)\) is a \(p\)-sweepout when \((\Phi^*\bar\lambda)^p\ne0\) and
\[
\lim_{\delta\downarrow0}\sup_{x\in X,\,y\in M}
\|\Phi(x)\|(B_\delta(y))=0.
\]
The \(p\)-width is the infimum of \(\sup_X\mass(\Phi)\) over these maps. This is the formulation of \cite[Definitions 4.1 and 4.3, p.~594]{MN}. Finite triangulated parameter spaces may be cubulated. The cup-power condition implies \(\omega_p\le\omega_{p+1}\). A uniform rescaling by a factor \(r\) in length multiplies the width by \(r^n\), since it multiplies every \(n\)-dimensional mass by \(r^n\). In particular, \(\omega_p(M_{r,s})=r^2\omega_p(M_{1,a})\).

We use the discretization theorem in the following form. If \(\Phi\) is a flat-continuous \(p\)-sweepout with no concentration of mass, there are discrete sweepouts \(\phi_i\) on successively finer vertex sets such that
\[
\sup_v\cF(\phi_i(v)-\Phi(v))\longrightarrow0,\qquad
\limsup_i\sup_v\mass(\phi_i(v))\le \sup_X\mass(\Phi).
\]
The discretizations determine a class of discrete \(p\)-sweepouts. This follows from Marques--Neves \cite[Theorem 3.6 and Lemmas 4.6--4.7, pp.~591 and 595]{MN}. If \(\Phi\) has maximum mass \(\omega_p\), the sequence is minimizing. For such a sequence the critical set consists of limits of the associated varifolds along vertex sequences whose masses tend to \(\omega_p\).

\subsection{Half-volume isoperimetry and reflection}

We use the half-volume theorem of Barthe--Maurey and Barthe in the formulation of Ros \cite[Theorem 3.8(c), p.~204]{Ros}. In a product of round spheres, the least perimeter among half-volume regions is the least of the areas obtained by cutting one factor along an equator. For \(M_{r,s}\), the two candidates are a hemisphere times the circle and the sphere times a semicircle. Their boundary areas are respectively
\[
(2\pi r)(2\pi s)=T,\qquad 2(4\pi r^2)=2A.
\]
Thus
\begin{equation}\label{eq:half}
I_{M_{r,s}}\bigl(\vol(M_{r,s})/2\bigr)=\min\{T,2A\}.
\end{equation}
The isoperimetric profile is understood in the finite-perimeter formulation. Equivalently, one can pass from smooth regions by strict \(BV\) approximation and a small volume adjustment. For the latter, choose a smooth vector field \(X\) such that \(\int_\Omega\operatorname{div}X\ne0\), which exists because \(D\chi_\Omega\ne0\) for a set of intermediate volume in a connected manifold. The derivative of the volume under the flow of \(X\) is nonzero at zero and the volume derivatives for approximating sets converge uniformly on a small time interval. This follows by expressing their volumes as integrals of the Jacobian of the flow. The correcting times tend to zero. The tangential Jacobians then converge uniformly to one, so the perimeters still converge. See \cite[Theorem 13.8 and Sect.~17.5, pp.~208--211]{Maggi} for the approximation and volume-fixing framework.

We also use the \(BV\) gluing formula \cite[Theorem 3.84, pp.~177--178]{AFP}. When two \(BV\) functions on opposite sides of a smooth face are glued, the derivative at the face has a jump term equal to the difference of their traces times a conormal. The two traces coincide for a function and its reflection. In particular, on doubling \(S^2(r)\times[0,\ell]\), a reflected set of finite relative perimeter has perimeter exactly twice its original relative perimeter. There is no contribution from the two glued faces.

\subsection{Allen--Cahn limits and parity}

Take a smooth even double-well potential \(W\) of the class considered by Gaspar and Guaraco. Put
\[
E_\varepsilon(u)=\int_M\left(\frac{\varepsilon}{2}|\nabla u|^2+
\frac{W(u)}{\varepsilon}\right)\,d\mu,\qquad
2\sigma=\int_{-1}^1\sqrt{2W(t)}\,dt.
\]
Following Gaspar and Guaraco \cite[Sects.~3.1--3.2]{GG},
for each integer $p\geq 1$, let $\mathcal F_p$ be the family
of compact symmetric subsets $K\subset H^1(M)$ with
cohomological index $\operatorname{Ind}_{\Z}(K)\geq p+1$,
where we set $\operatorname{Ind}_{\Z}(K)=\infty$ if $0\in K$.
Define
\[
c_\varepsilon(p)=
\inf_{K\in\mathcal F_p}\sup_{u\in K}E_\varepsilon(u).
\]
The inequalities of Gaspar--Guaraco \cite[Theorem 6.1, p.~25]{GG} and Dey \cite[Theorem 1.2, p.~984]{Dey} imply
\begin{equation}\label{eq:Dey}
\lim_{\varepsilon\downarrow0}\frac{c_\varepsilon(p)}{2\sigma}
=\omega_p(M).
\end{equation}
Since \(\omega_p(M)>0\) and \(E_\varepsilon(0)=W(0)\vol(M)/\varepsilon
\to\infty\) as \(\varepsilon\downarrow0\), it follows from
\eqref{eq:Dey} that \(0<c_\varepsilon(p)<E_\varepsilon(0)\) for each
fixed \(p\) and all sufficiently small \(\varepsilon\).
By Gaspar and Guaraco \cite[Theorems~3.2--3.3]{GG}, there exists
a critical point \(u_\varepsilon\) of \(E_\varepsilon\) with energy
\(c_\varepsilon(p)\), Morse index at most \(p\), and
\(|u_\varepsilon|\leq 1\). Since the constant solutions \(\pm1\)
have zero energy, the strong maximum principle gives
\(|u_\varepsilon|<1\) on \(M\).

In ambient dimension three, bounded-energy, bounded-index compactness yields a subsequence with a stationary integral limit
\[
V=\sum_{j=1}^N m_j|\Sigma_j|,\qquad
\|V\|(M)=\omega_p(M),
\]
where \(\Sigma_j\) are disjoint connected smooth closed embedded minimal surfaces and \(m_j\) are positive integers. See Guaraco \cite[Theorem 3.8, p.~101, and Appendix B, pp.~127--130]{Gua} and the statement in Dey \cite[Theorem 2.7, p.~994]{Dey}. 
The compactness and parity results of Hutchinson--Tonegawa
\cite[Sect.~2.1 and Theorem~1(2), (4)]{HT}, with the Riemannian
adaptation discussed in
\cite[Appendix~B, pp.~127--130]{Gua}, imply that, after
passing to a further subsequence,
\[
u_\varepsilon\longrightarrow 2\chi_E-1
\quad\text{in }L^1(M)
\]
for some set \(E\subset M\) of finite perimeter. Moreover,
\(\partial^*E\subset\operatorname{spt}\|V\|\), and the
multiplicity of \(V\) is odd at \(\mathcal H^2\)-almost every
point of \(\partial^*E\) and even at \(\mathcal H^2\)-almost
every point of \(\operatorname{spt}\|V\|\setminus\partial^*E\).
Thus, as mod-2 chains,
\begin{equation}\label{eq:parity}
\partial\cur{E}=\sum_{j=1}^N(m_j\bmod 2)\cur{\Sigma_j}.
\end{equation}
Only the existence of an Allen--Cahn limit with this mass
and parity property is needed for the odd-width computation.

\section{Bounds from product sweepouts and reflection}\label{sec:bounds}

\begin{lemma}\label{lem:bisect}
Let \(\Phi\) be a \(p\)-sweepout on a closed connected \(M\). Given measurable subsets \(U_1,\dots,U_p\subset M\), some cycle of \(\Phi\) has a filling \(\Omega\) with
\(\vol(\Omega\cap U_i)=\vol(U_i)/2\) for all \(i\).
\end{lemma}

\begin{proof}
Pull back the double cover of fillings by \(\Phi\) to obtain
\(\pi:\widetilde X\to X\). Its class is
\(\lambda=\Phi^*\bar\lambda\in H^1(X;\mathbb Z_2)\).
A point of \(\widetilde X\) consists of a parameter \(x\in X\)
together with a choice of filling \(\Omega\) of \(\Phi(x)\).
The deck transformation \(\tau\) exchanges \(\Omega\) and
its complement \(M\setminus\Omega\), up to sets of volume zero.
For \(i=1,\ldots,p\), define
\[
F_i(x,\Omega)
  =\vol(\Omega\cap U_i)-\tfrac12\vol(U_i).
\]
For any two fillings \(\Omega\) and \(\Omega'\), we have
\[
\bigl|\vol(\Omega\cap U_i)-\vol(\Omega'\cap U_i)\bigr|
 \le \vol\bigl((\Omega\triangle\Omega')\cap U_i\bigr)
 \le \vol(\Omega\triangle\Omega').
\]
Since convergence in the space of fillings is measured by the
volume of the symmetric difference, each \(F_i\) is continuous.
Moreover,
\[
\vol\bigl((M\setminus\Omega)\cap U_i\bigr)
  =\vol(U_i)-\vol(\Omega\cap U_i),
\]
so the map \(F=(F_1,\ldots,F_p)\) satisfies \(F\circ\tau=-F\).

Suppose that \(F\) has no zero. Then \(G=F/|F|\) defines a continuous
map \(\widetilde X\to S^{p-1}\) with \(G\circ\tau=-G\). It therefore
descends to a map \(h:X\to\mathbb{RP}^{p-1}\), given by
\(h(\pi(\tilde x))=[G(\tilde x)]\). The map
\(\tilde x\mapsto(\pi(\tilde x),G(\tilde x))\) identifies
\(\widetilde X\to X\) with the pullback by \(h\) of the antipodal
cover \(S^{p-1}\to\mathbb{RP}^{p-1}\). Indeed, the two points over
each \(x\) are sent to the two antipodal lifts of \(h(x)\).
Thus, if \(\alpha\) denotes the class of the antipodal cover, then
\[
\lambda=h^*\alpha,
\qquad
\lambda^p=h^*(\alpha^p)=0,
\]
because \(H^p(\mathbb{RP}^{p-1};\mathbb Z_2)=0\).
This contradicts the \(p\)-sweepout condition \(\lambda^p\ne0\).

Therefore, there is a parameter \(x\in X\) and a filling
\(\Omega\) of \(\Phi(x)\) such that
\[
\vol(\Omega\cap U_i)=\tfrac12\vol(U_i)
\qquad\text{for every }i=1,\ldots,p.
\]
The complementary filling satisfies the same equalities.
This is the volume-bisection principle in \cite[p.~323]{MNsurvey}.
\end{proof}

\begin{proposition}\label{prop:bounds}
For every \(p\ge1\),
\begin{equation}\label{eq:bounds}
\min\{T,pA\}\le\omega_p(M_{r,s})\le
\min\left\{T\lfloor\sqrt p\rfloor,\,
2A\left\lceil\tfrac p2\right\rceil\right\}.
\end{equation}
The first width also satisfies \(\omega_1(M_{r,s})\ge\min\{T,2A\}\).
\end{proposition}

\begin{proof}
For the last assertion, apply Lemma~\ref{lem:bisect} with \(U_1=M_{r,s}\), then use \eqref{eq:half}. For \(p=1\) the general lower bound already follows. For \(p\ge2\), partition \(S^1(s)\), up to its division points, into \(p\) open arcs \(I_i\) of length \(\ell=2\pi s/p\). Put \(U_i=S^2(r)\times I_i\). In a \(p\)-sweepout take a filling \(\Omega\) which bisects every \(U_i\). The double of \(\overline U_i\) is \(S^2(r)\times S^1(2s/p)\), since the new circle has length \(2\ell\). The reflected region has volume \(2(A\ell/2)=A\ell\), half the volume of the double. Its perimeter is \(2\per(\Omega;U_i)\), by the gluing formula above. Equation \eqref{eq:half} applied to the double gives
\[
2\per(\Omega;U_i)\ge
\min\{(2\pi r)(4\pi s/p),\,2A\}
=2\min\{T/p,A\}.
\]
The interiors of the \(U_i\) are disjoint. Any perimeter on their common faces is omitted from the sum of the relative perimeters. Therefore the sweepout contains a cycle of mass at least
\[
\sum_{i=1}^p\per(\Omega;U_i)\ge p\min\{T/p,A\}=\min\{T,pA\}.
\]

For the first upper bound, Chodosh--Mantoulidis \cite[Theorem 1.4, p.~247]{CM} give \(\omega_p(S^2(r))=2\pi r\lfloor\sqrt p\rfloor\). Apply the submersion inequality of Chen--Gaspar \cite[Theorem A, p.~2]{CG} to the projection onto \(S^2(r)\), whose fibers have length \(2\pi s\). This gives the first term of the minimum in the upper bound.

For the second term, put \(k=\lceil p/2\rceil\) and let
\[
V_k=\operatorname{span}_{\mathbb R}
\{1,\cos\theta,\sin\theta,\ldots,\cos(k\theta),\sin(k\theta)\}.
\]
Equip \(V_k\) with the Euclidean norm on its coefficients, so that
its unit sphere is \(S^{2k}\). For \(q\in S^{2k}\), set
\[
\Omega_q=S^2(r)\times\{\theta:q(\theta)>0\}.
\]

Every \(q\in S^{2k}\) is nonzero and has at most \(2k\) distinct
zeros on the circle. Indeed, writing
\(q(\theta)=\sum_{j=-k}^{k}c_jz^j\), where \(z=e^{i\theta}\),
we see that \(z^kq(\theta)\) is the restriction to the unit circle
of a nonzero polynomial of degree at most \(2k\). In particular,
the zero set of \(q\) has measure zero. If \(q_\ell\to q\) in
coefficients, then \(q_\ell\to q\) uniformly, so for every
\(\theta\) with \(q(\theta)\ne0\), the signs of \(q_\ell(\theta)\)
and \(q(\theta)\) eventually agree. Dominated convergence gives
\(
\vol(\Omega_{q_\ell}\triangle\Omega_q)\rightarrow0.
\)
So, for the associated mod-\(2\) boundaries,
\[
\mathcal F\bigl(\partial[\![\Omega_{q_\ell}]\!]
                  -\partial[\![\Omega_q]\!]\bigr)
 \le \vol(\Omega_{q_\ell}\triangle\Omega_q)
 \longrightarrow0.
\]
Here the symmetric difference, viewed as a mod-\(2\) chain, is a
filling of the difference of the two boundaries. Up to a set of volume zero, \(\Omega_{-q}\) is the complement of
\(\Omega_q\). Their mod-\(2\) boundaries therefore agree, and the
boundary map descends to a flat-continuous map
\[
\Psi:\mathbb{RP}^{2k}\longrightarrow
\cZ_2^0(M_{r,s};\Z),
\qquad
\Psi([q])=\partial\cur{\Omega_q}.
\]
The lift \(q\mapsto([q],\Omega_q)\) identifies the antipodal double
cover with the pullback by \(\Psi\) of the double cover of fillings.
Indeed, over each \([q]\), the two unit representatives \(q\) and
\(-q\) give the two complementary fillings of \(\Psi([q])\).
Thus \(\Psi^*\bar\lambda=\alpha\), where \(\alpha\) is the generator
of \(H^1(\mathbb{RP}^{2k};\mathbb Z_2)\). Since \(p\le 2k\), we have
\[
\Psi^*(\bar\lambda^p)=\alpha^p\ne0.
\]

The boundary consists of one slice \(S^2(r)\times\{\theta_0\}\)
for each zero \(\theta_0\) at which \(q\) changes sign. To see this,
observe that the indicator of \(\{q>0\}\) is constant on each
interval between consecutive zeros. A zero contributes to the
boundary precisely when the indicator takes different values on
its two sides. Each contributing slice has area \(A\), and hence
\[
\mathbf M(\Psi([q]))\le 2kA
\qquad\text{for every }[q]\in\mathbb{RP}^{2k}.
\]

Finally, let \(B_\delta(x)\) be an ambient ball with
\(0<\delta<\pi r\). The projection to \(S^2(r)\) is \(1\)-Lipschitz
on the product and is an isometry on each slice. Thus the portion
of any slice inside \(B_\delta(x)\) has area at most that of the
geodesic disk of radius \(\delta\) centered at the projection of
\(x\), namely
\[
2\pi r^2\bigl(1-\cos(\delta/r)\bigr)\le\pi\delta^2.
\]
Summing over the at most \(2k\) contributing slices gives
\[
\sup_{[q]\in\mathbb{RP}^{2k}}\sup_x
\|\Psi([q])\|(B_\delta(x))\le 2k\pi\delta^2
\longrightarrow0
\qquad\text{as }\delta\downarrow0.
\]
This proves that \(\Psi\) has no concentration of mass. It is
therefore a \(p\)-sweepout with maximum mass at most
\(2\lceil p/2\rceil A\).
\end{proof}

\begin{proof}[Proof of Theorem~\ref{thm:low}]
The first-width lower bound and \eqref{eq:bounds} at \(p=2\) give
\[
\min\{T,2A\}\le\omega_1\le\omega_2\le\min\{T,2A\}.
\]
For \(p=3\), \eqref{eq:bounds} gives
\(\min\{T,3A\}\le\omega_3\le T\). These bounds coincide when
\(T\le3A\), equivalently \(a\le3/\pi\). On \(2/\pi<a\le3/\pi\), one has \(T>2A\), which proves the strict inequality.
\end{proof}

\section{The long-circle regime}\label{sec:long}

\begin{lemma}\label{lem:area}
Assume \(a>1/2\). If \(\Sigma\subset M_{r,s}\) is a connected smooth closed embedded minimal surface and is different from a spherical slice, then
\[
\area(\Sigma)> aA.
\]
\end{lemma}

\begin{proof}
Fix \(x\in\Sigma\) and put \(\rho=d_{M_{r,s}}(x,\cdot)\). The sectional curvatures of the product are at most \(r^{-2}\), and the injectivity radius is \(\pi\min\{r,s\}\). The hypothesis \(a>1/2\) ensures that \(R=\pi r/2\) is smaller than the injectivity radius. On the punctured ball \(B_R(x)\), Hessian comparison \cite[Theorem 11.7(a), p.~327]{Lee} gives
\[
\operatorname{Hess}_{M_{r,s}}\rho
\ge \frac1r\cot(\rho/r)(g-d\rho\otimes d\rho).
\]
Set \(f=\cos(\rho/r)\), which is smooth also at the center. On the punctured ball,
\[
\operatorname{Hess}_{M_{r,s}}f
=-\frac{\sin(\rho/r)}{r}\operatorname{Hess}_{M_{r,s}}\rho
-\frac{\cos(\rho/r)}{r^2}d\rho\otimes d\rho
\le -\frac{f}{r^2}g.
\]
Here multiplication by the negative coefficient of \(\operatorname{Hess}\rho\) reverses the comparison. The \(d\rho\otimes d\rho\) terms then cancel. The inequality extends to the center by continuity. The trace on \(T\Sigma\), together with vanishing of the mean curvature vector, gives \(\Delta_\Sigma f\le -2f/r^2\).

For \(0<u<\pi/2\), define
\[
B(u)=\area(\Sigma\cap B_{ru}(x)),\qquad
F(u)=\int_{\Sigma\cap B_{ru}(x)} f\,d\mu_\Sigma.
\]
The set where the tangential gradient of \(\rho\) vanishes, away from the center, has zero area. In fact the corresponding critical set of \(f|_\Sigma\) lies locally in a regular zero set of a component of its gradient, since \(\Delta_\Sigma f<0\) there. The center itself has zero area. Coarea therefore gives absolute continuity of \(B,F\), and at almost every \(u\) their derivatives satisfy
\[
B'(u)=r\int_{\Sigma\cap\partial B_{ru}(x)}
\frac{1}{|\nabla_\Sigma\rho|}\,d\ell,\qquad F'(u)=\cos u\,B'(u).
\]
For a regular level, its exterior conormal in the cut surface is
\(\nabla_\Sigma\rho/|\nabla_\Sigma\rho|\). The divergence theorem gives
\[
\frac{2}{r^2}F(u)
\le \frac{\sin u}{r}
\int_{\Sigma\cap\partial B_{ru}(x)}
|\nabla_\Sigma\rho|\,d\ell
\le \frac{\sin u}{r^2}B'(u),
\]
where the last inequality uses \(|\nabla_\Sigma\rho|\le1\). Thus \(F'(u)\ge2\cot u\,F(u)\), and \(F(u)/\sin^2u\) is nondecreasing. At the center the embedded surface has density one, so \(B(u)=\pi r^2u^2+o(u^2)\). Since \(f\) tends uniformly to one on these shrinking balls, \(F(u)/\sin^2u\to\pi r^2\). It follows that
\[
B'(u)\ge2\pi r^2\sin u,\qquad B(u)\ge2\pi r^2(1-\cos u).
\]
Monotone convergence as \(u\uparrow\pi/2\) gives
\(\area(\Sigma\cap B_R(x))\ge2\pi r^2\).

Write \(\pi_1:M_{r,s}\to S^1(s)\) for projection onto the circle. The restriction \(\pi_1|_\Sigma\) is onto. Otherwise its image would lie in the complement of a point of the circle, on which arclength defines a real coordinate. The restriction of that coordinate to \(\Sigma\) is harmonic because its ambient Hessian and the mean curvature vector both vanish. A harmonic function on the closed connected \(\Sigma\) is constant. The surface would then be a slice, since its inclusion into the slice is open by equal dimension and its image is closed by compactness.

For \(\tau\in S^1(s)\), let \(W_\tau\) be the product of \(S^2(r)\) with the open circular arc of radius \(R\) about \(\tau\). For any point \(x_\tau\in\Sigma\) over \(\tau\), the ball \(B_R(x_\tau)\) lies in \(W_\tau\). Thus \(\area(\Sigma\cap W_\tau)\ge2\pi r^2\). Fubini's theorem counts each point of \(\Sigma\) for a set of centers of length \(2R=\pi r\), so
\[
\pi r\,\area(\Sigma)
=\int_{S^1(s)}\area(\Sigma\cap W_\tau)\,d\tau
\ge (2\pi s)(2\pi r^2).
\]
This gives \(\area(\Sigma)\ge4\pi rs=aA\).

To prove strictness, we show that for every \(\tau\) in some
nonempty open arc, \(\Sigma\cap W_\tau\) contains a surface patch
of positive area in addition to \(\Sigma\cap B_R(x_\tau)\).

Orient the circle and interpret \(\tau+R\) as translation by
arclength \(R\) in the positive direction. By Sard's theorem, the
critical values of \(\pi_1|_\Sigma\) have arclength measure zero.
Their translate by \(-R\) also has measure zero. We may therefore
choose \(\tau_0\) such that both \(\tau_0\) and \(\tau_0+R\) are
regular values. Fix \(x_0=(a_0,\tau_0)\in\Sigma\), which exists
by surjectivity.

The fiber over \(\tau_0+R\) is nonempty by surjectivity and is a
smooth one-dimensional submanifold by regularity. Since its circle
coordinate is fixed, its spherical coordinate varies along the
fiber. Choose \(y_0=(b_0,\tau_0+R)\) in this fiber with
\(b_0\ne a_0\). Because \(R<\pi s\), the circle distance from
\(\tau_0\) to \(\tau_0+R\) is exactly \(R\). The product distance
formula then gives
\[
d_M(x_0,y_0)^2
  =d_{S^2(r)}(a_0,b_0)^2+R^2>R^2.
\]

Since \(d(\pi_1|_\Sigma)_{y_0}\) is surjective, there is a smooth
curve \(y(h)\) in \(\Sigma\) with \(y(0)=y_0\) and
\(\pi_1(y(h))=\tau_0+R-h\) for small \(h\). For sufficiently small
\(h>0\), the circle distance from \(\pi_1(y(h))\) to \(\tau_0\)
is \(R-h<R\), while continuity gives \(d_M(x_0,y(h))>R\).
Thus \(y=y(h)\) lies strictly inside \(W_{\tau_0}\) and strictly
outside the closed ball of radius \(R\) about \(x_0\).

Regularity at \(x_0\) also gives a smooth local section
\(\tau\mapsto x_\tau\in\Sigma\) of \(\pi_1|_\Sigma\) with
\(x_{\tau_0}=x_0\). The two inequalities
\[
d_{S^1}(\pi_1(y),\tau_0)<R,
\qquad
d_M(y,x_{\tau_0})>R
\]
are strict. By continuity in both the surface point and the center
parameter, there exist an open neighborhood \(U\) of \(y\) in
\(\Sigma\) and an open arc \(I\) containing \(\tau_0\) such that
\[
U\subset W_\tau\setminus\overline{B_R(x_\tau)}
\qquad\text{for every }\tau\in I.
\]
In particular, the same positive-area patch \(U\) contributes for
every center in \(I\). Using the ball area estimate, we obtain
\[
\operatorname{Area}(\Sigma\cap W_\tau)
\ge \operatorname{Area}(\Sigma\cap B_R(x_\tau))
   +\operatorname{Area}(U)
\ge 2\pi r^2+\operatorname{Area}(U)
\qquad (\tau\in I).
\]
The lower bound \(2\pi r^2\) holds for every center, and the
additional term integrates to
\(\operatorname{length}(I)\operatorname{Area}(U)>0\).
This yields strictness in the Fubini estimate.
\end{proof}

\begin{proof}[Proof of Theorem~\ref{thm:long}]
If \(p=2k\) and \(a\ge2k/\pi\), then \(T=\pi aA\ge2kA\), so both bounds in \eqref{eq:bounds} force \(\omega_{2k}=2kA\).

For \(p=2k-1\) and \(a\ge2k\), we have \(T\ge(2k-1)A\). The same proposition gives
\[
(2k-1)A\le\omega_{2k-1}\le2kA.
\]
Let \(V\) be an Allen--Cahn limit of mass \(\omega_{2k-1}\)
satisfying \eqref{eq:parity}, as in Section~2.3.
Suppose that \(\|V\|(M_{r,s})<2kA\).
By Lemma~\ref{lem:area}, any component other than a spherical
slice would have area greater than \(aA\geq 2kA\). Thus
\(V=\sum_{j=1}^N m_j|S_j|\), where the \(S_j\) are spherical slices.
All the slices are homologous, and their common class
\(h\in H_2(M_{r,s};\Z)\) is nonzero since each slice intersects
\(\{x\}\times S^1(s)\) transversely in a single point for any
\(x\in S^2(r)\). Passing to homology in \eqref{eq:parity}, we obtain
\[
0=\sum_{j=1}^N m_j[S_j]
=\left(\sum_{j=1}^N m_j\right)h.
\]
Since \(h\) has order two, \(\sum_{j=1}^N m_j\) is even.
Hence \(\|V\|(M_{r,s})=A\sum_{j=1}^N m_j\) is an even multiple
of \(A\), contradicting
\((2k-1)A\leq\|V\|(M_{r,s})<2kA\).
It follows that \(\omega_{2k-1}=2kA\), including the endpoint
\(a=2k\).
\end{proof}

\section{Critical realizations}\label{sec:realizations}

\begin{lemma}\label{lem:optimal}
Let \(\Phi\) be a flat-continuous \(p\)-sweepout with no concentration of mass and with maximum mass \(\omega_p\). Suppose \(\mass(\Phi(x_0))=\omega_p\) and that \(|\Phi(x_0)|\) is stationary with smooth embedded support. Then \(|\Phi(x_0)|\) realizes \(\omega_p\) in the sense of Theorem~\ref{thm:realize}.
\end{lemma}

\begin{proof}
Use the discretizations \(\phi_i\) from Section~\ref{sec:prelim} and choose vertices \(v_i\to x_0\). Their flat limit is \(\Phi(x_0)\), by flat continuity and uniform flat approximation on vertices. The upper mass control and lower semicontinuity give
\(\mass(\phi_i(v_i))\to\mass(\Phi(x_0))=\omega_p\).
For clarity, in codimension one the resulting varifold convergence can be seen by choosing fillings \(\Omega_i,\Omega\) with \(\chi_{\Omega_i}\to\chi_\Omega\) in \(L^1\), using a local sheet of the boundary covering. Their perimeters converge, so their distributional derivatives converge strictly as vector measures. Reshetnyak's continuity theorem \cite[Theorem 2.39, p.~68]{AFP}, applied to continuous integrands of the unoriented tangent plane \(\nu^\perp\), gives \(|\phi_i(v_i)|\to|\Phi(x_0)|\). The assertion for a manifold follows by using local orthonormal frames and a partition of unity. The discretizations form a minimizing sequence, and the convergence places the varifold in its critical set.
\end{proof}

\begin{proof}[Proof of Theorem~\ref{thm:realize}]
We first
construct the sweepout that realizes the equatorial tori. For a unit
coefficient vector \(c=(b_0,b)\in S^3\subset\mathbb R\times\mathbb R^3\),
define
\[
f_c(x)=b_0+\langle b,x/r\rangle,
\qquad
\Omega_c=\{x\in S^2(r):f_c(x)>0\}\times S^1(s).
\]
If \(b\ne0\), the zero set of \(f_c\) is the intersection of the
sphere with the plane \(\langle b,x\rangle=-rb_0\). This intersection
is a circle, a point, or the empty set. If \(b=0\), then \(b_0=\pm1\)
and the zero set is empty. In every case the zero set has spherical
area zero.

If \(c_j\to c\), then \(f_{c_j}\to f_c\) uniformly. At every point
where \(f_c\ne0\), the signs of \(f_{c_j}\) and \(f_c\) eventually
agree. Dominated convergence therefore gives
\(
\operatorname{Vol}_M(\Omega_{c_j}\triangle\Omega_c)\rightarrow0.
\)
The mod-\(2\) chain associated with the symmetric difference fills
the difference of the boundary cycles, so
\[
\mathcal F\bigl(\partial[\![\Omega_{c_j}]\!]
              -\partial[\![\Omega_c]\!]\bigr)
\le \operatorname{Vol}_M(\Omega_{c_j}\triangle\Omega_c).
\]
Also, \(f_{-c}=-f_c\), so \(\Omega_{-c}\) is the complement of
\(\Omega_c\) up to a set of volume zero. The two fillings have the
same mod-\(2\) boundary, and we obtain a flat-continuous map
\[
\Psi:\RP^3\longrightarrow\mathcal Z_2(M;\mathbb Z_2),
\qquad
\Psi([c])=\partial[\![\Omega_c]\!].
\]
Over each \([c]\), the two representatives \(c\) and \(-c\) give
the two complementary fillings of \(\Psi([c])\). The lift
\(c\mapsto([c],\Omega_c)\) thus identifies the antipodal cover
\(S^3\to\RP^3\) with the pullback of the double cover of fillings.
So, \(\Psi^*\bar\lambda=\alpha\), where \(\alpha\) is the
generator of \(H^1(\RP^3;\mathbb Z_2)\). In particular,
\[
\Psi^*(\bar\lambda^p)=\alpha^p\ne0
\qquad\text{for }p=1,2,3.
\]

When \(|b_0|<|b|\), the plane \(\langle b,x\rangle=-rb_0\) is at
distance \(r|b_0|/|b|\) from the origin. Its intersection with the
sphere is therefore a latitude circle \(C_c\) of Euclidean radius
\[
\varrho_c=r\sqrt{1-\frac{b_0^2}{|b|^2}}.
\]
The boundary cycle is \(C_c\times S^1(s)\), with multiplicity one.
When \(|b_0|\ge |b|\), the positive region is empty or full up to
a set of measure zero, so its boundary cycle is zero. This includes
the tangent-plane case \(|b_0|=|b|\).

To check that \(\Psi\) has no concentration of mass, fix an ambient
ball \(B_\delta((x,t))\) with \(0<\delta<\pi s\). Both factor
projections are \(1\)-Lipschitz. The part of \(C_c\times S^1(s)\)
in this ball is therefore contained in
\[
\bigl(C_c\cap B^{S^2(r)}_\delta(x)\bigr)
\times B^{S^1(s)}_\delta(t).
\]
The spherical ball is contained in the Euclidean ball of radius
\(\delta\) about \(x\), since Euclidean chord distance is at most
spherical distance. A Euclidean circle of radius \(\varrho\le\delta\)
has total length at most \(2\pi\delta\). 
Suppose that \(\varrho>\delta\) and that the ball meets the circle.
The intersection of the ball with the plane of the circle is a disk
of radius at most \(\delta\). This disk cuts out a single arc on the
circle. The angle subtended by the arc is less than \(\pi\), since
otherwise its closure would contain two antipodal points at distance
\(2\varrho>2\delta\). The chord joining the endpoints has length
at most \(2\delta\). Hence the length of the arc is bounded by

\[
2\varrho\arcsin(\delta/\varrho)\le \pi\delta.
\]
In either case, the spherical factor contributes at most
\(2\pi\delta\) in length. The circle factor contributes at most
\(2\delta\). Since the induced metric on the torus is the product
metric, it follows that
\[
\sup_{[c]\in\RP^3}\sup_{z\in M}
\|\Psi([c])\|(B_\delta(z))\le4\pi\delta^2.
\]
Together with the cohomological computation, this proves that
\(\Psi\) is a \(p\)-sweepout for \(p=1,2,3\).

The area of a nonzero cycle is
\[
(2\pi\varrho_c)(2\pi s)
=T\sqrt{1-\frac{b_0^2}{|b|^2}},
\qquad T=(2\pi r)(2\pi s).
\]
Thus the maximum is \(T\), and it is attained at \(b_0=0\).
At these parameters the defining plane passes through the origin.
Varying \(b\) gives every equator of \(S^2(r)\). Each equator is
a geodesic, so its product with \(S^1(s)\) is totally geodesic
and hence stationary. In the stated ranges where \(\omega_p=T\),
the sweepout is optimal and Lemma~\ref{lem:optimal} gives the
critical realization of each of these tori.

For the slice realization, use the trigonometric sweepout of
Proposition~\ref{prop:bounds}, parametrized by \(\RP^{2k}\).
Given distinct angles \(\theta_1,\ldots,\theta_{2k}\) modulo \(2\pi\),
set
\[
q(\theta)=\prod_{j=1}^{2k}
\sin\left(\frac{\theta-\theta_j}{2}\right).
\]
In the exponential expansion of the product, each factor
contributes a frequency \(1/2\) or \(-1/2\). The sum of \(2k\)
such frequencies is an integer between \(-k\) and \(k\).
Thus \(q\) is a real trigonometric polynomial of degree at most
\(k\), and its coefficient vector can be normalized to have unit
length without changing its positive set.

The zeros of \(q\) are precisely the prescribed angles modulo
\(2\pi\). At \(\theta_j\), the \(j\)-th factor has a simple zero
and all other factors are nonzero. Hence \(q\) changes sign at
each \(\theta_j\). The indicator of \(\{q>0\}\) jumps once at
each of these points, so the associated mod-\(2\) boundary has
one copy of each slice \(S^2(r)\times\{\theta_j\}\). The slices
are totally geodesic in the product and their total area is
\(2kA\). This is the maximum mass of the trigonometric sweepout.
For \(p\in\{2k-1,2k\}\) with \(\omega_p=2kA\), the family is
therefore optimal and Lemma~\ref{lem:optimal} gives the critical
realization of the prescribed union.

Finally, suppose \(a\ge2k\) and \(p\in\{2k-1,2k\}\).
Theorem~\ref{thm:long} gives \(\omega_p=2kA\). Write any regular
realization as
\[
V=\sum_{i=1}^{N}m_i|\Sigma_i|,
\qquad
\|V\|(M)=\sum_{i=1}^{N}m_i\operatorname{Area}(\Sigma_i)=2kA,
\]
where the \(\Sigma_i\) are distinct connected closed embedded
minimal surfaces and \(m_i\) are positive integers. If some
\(\Sigma_i\) were different from a slice, the strict estimate in
Lemma~\ref{lem:area} would give
\[
m_i\operatorname{Area}(\Sigma_i)
\ge \operatorname{Area}(\Sigma_i)>aA\ge2kA,
\]
which exceeds the total mass. Thus every component is a slice.
Since each slice has area \(A\), the mass identity gives
\(\sum_{i=1}^{N}m_i=2k\).
\end{proof}

\begin{remark}
The distinction between a critical realization and a mere equality of area is relevant at parameters where two different types of stationary surfaces have the same area. The two explicit families show that both types occur as critical limits at \(a=2/\pi\) for \(p=1,2\). Classification at smaller values of \(a\) than those in the last part of Theorem~\ref{thm:realize} remains open here.

For the spherical slice the second variation on functions is \(\int|\nabla u|^2\), since the slice is totally geodesic and the normal points along the circle, in which direction the ambient Ricci tensor vanishes. For the equatorial torus the normal points along the sphere and the corresponding Ricci curvature is \(r^{-2}\). The eigenvalues of the second-variation operator on the torus are therefore
\[
\frac{m^2-1}{r^2}+\frac{n^2}{s^2},\qquad (m,n)\in\mathbb Z^2.
\]
If \(a<1\), the only negative eigenvalue comes from the constant mode. This includes all of the torus ranges in Theorem~\ref{thm:realize}. In particular, on \(2/\pi<a\le3/\pi\) the first two widths are realized by a stable union of slices and the third admits a connected realization of index one.
\end{remark}

\section*{Acknowledgments}
The authors thank Fernando C. Marques for his encouragement of their research on the computation of min--max widths. The second author also thanks him for the suggestions and encouragement to investigate this problem that he offered during the Workshop on Differential Geometry in Maceió, Alagoas. He is also grateful to Lucas Ambrozio for his warm welcome and helpful discussions during IMPA's 2025 Summer Postdoctoral Program, and to the institute for its warm hospitality.

\section*{Funding}
The first author was partially supported by the Brazilian National Council for Scientific and Technological Development, Brazil [Grants: 402563/2023-9 and 304381/2026-8 to M.B.], and both were partially supported by Coordination for the Improvement of Higher Education Personnel [Finance code - 001].

\section*{Data Availability}
Data availability is not applicable to this article, as no data sets were generated or analyzed in the course of this research.

\section*{Conflict of Interest}
The authors declare that they have no conflict of interest related to this article.

\section*{AI disclosure}

A generative AI tool was used to assist with language editing, organization of the exposition, and discussion and checking of selected calculations. The authors take full responsibility for the mathematical statements, proofs, and references.


\begin{thebibliography}{99}

\bibitem{AFP}
Ambrosio, L.;  Fusco, N.;  Pallara, D.:
\emph{Functions of bounded variation and free discontinuity problems}.
Oxford Mathematical Monographs. Clarendon Press, Oxford (2000).

\bibitem{BL}
Batista, M.;  Lima, A.:
Min-max widths of the real projective \(3\)-space.
Trans. Amer. Math. Soc. \textbf{375}, no.~7, 5239--5258 (2022).
\doi{10.1090/tran/8682}.

\bibitem{BM}
Batista, M.;  Martins, M. B.:
A gap in the Morse index of minimal hypersurfaces in the product of spheres.
J. Geom. Anal. \textbf{34}, no.~7, Paper No.~213, 19 pp. (2024).
\doi{10.1007/s12220-024-01648-z}.

\bibitem{CG}
Chen, J.;  Gaspar, P.:
Volume spectrum of fiber bundles and the widths of Berger spheres.
Preprint, arXiv:2505.09548v2 (2025).
\doi{10.48550/arXiv.2505.09548}.

\bibitem{CM}
Chodosh, O.;  Mantoulidis, C.:
The \(p\)-widths of a surface.
Publ. Math. Inst. Hautes \'{E}tudes Sci. \textbf{137}, 245--342 (2023).
\doi{10.1007/s10240-023-00141-7}.

\bibitem{Dey}
Dey, A.:
A comparison of the Almgren--Pitts and the Allen--Cahn min--max theory.
Geom. Funct. Anal. \textbf{32}, no.~5, 980--1040 (2022).
\doi{10.1007/s00039-022-00610-x}.

\bibitem{GG}
Gaspar, P.;  Guaraco, M. A. M.:
The Allen--Cahn equation on closed manifolds.
Calc. Var. Partial Differential Equations \textbf{57}, no.~4, Paper No.~101 (2018).
\doi{10.1007/s00526-018-1379-x}.

\bibitem{Gua}
Guaraco, M. A. M.:
Min-max for phase transitions and the existence of embedded minimal hypersurfaces.
J. Differential Geom. \textbf{108}, no.~1, 91--133 (2018).
\doi{10.4310/jdg/1513998031}.

\bibitem{HT}
Hutchinson, J. E.;  Tonegawa, Y.:
Convergence of phase interfaces in the van der Waals--Cahn--Hilliard theory.
Calc. Var. Partial Differential Equations \textbf{10}, no.~1, 49--84 (2000).
\doi{10.1007/PL00013453}.

\bibitem{Lee}
Lee, J. M.:
\emph{Introduction to Riemannian manifolds}.
2nd ed. Graduate Texts in Mathematics, vol.~176. Springer, Cham (2018).
\doi{10.1007/978-3-319-91755-9}.

\bibitem{LMN}
Liokumovich, Y.;  Marques, F. C.;  Neves, A.:
Weyl law for the volume spectrum.
Ann. of Math. (2) \textbf{187}, no.~3, 933--961 (2018).
\doi{10.4007/annals.2018.187.3.7}.

\bibitem{Maggi}
Maggi, F.:
\emph{Sets of finite perimeter and geometric variational problems}.
Cambridge Studies in Advanced Mathematics, vol.~135. Cambridge University Press, Cambridge (2012).
\doi{10.1017/CBO9781139108133}.

\bibitem{MN}
Marques, F. C.;  Neves, A.:
Existence of infinitely many minimal hypersurfaces in positive Ricci curvature.
Invent. Math. \textbf{209}, no.~2, 577--616 (2017).
\doi{10.1007/s00222-017-0716-6}.

\bibitem{MNsurvey}
Marques, F. C.;  Neves, A.:
The space of cycles, a Weyl law for minimal hypersurfaces and Morse index estimates.
Surv. Differ. Geom. \textbf{22}, 319--329 (2017).
\doi{10.4310/SDG.2017.V22.N1.A12}.

\bibitem{PR}
Pedrosa, R. H. L.;  Ritor\'e, M.:
Isoperimetric domains in the Riemannian product of a circle with a simply connected space form and applications to free boundary problems.
Indiana Univ. Math. J. \textbf{48}, no.~4, 1357--1394 (1999).
\doi{10.1512/iumj.1999.48.1614}.

\bibitem{Ros}
Ros, A.:
The isoperimetric problem.
In: \emph{Global Theory of Minimal Surfaces}, Clay Math. Proc., vol.~2,
pp.~175--209. Amer. Math. Soc., Providence, RI (2005). \href{https://mathscinet.ams.org/mathscinet/relay-station?mr=2167260}{MR2167260}

\end{thebibliography}
\end{document}